\documentclass[11pt,reqno]{amsart}
\usepackage[T1]{fontenc}
\usepackage{lmodern}
\usepackage{amsmath,amssymb}
\usepackage[margin=1.16in]{geometry}
\usepackage{microtype}
\usepackage{tikz}
\usepackage[hidelinks]{hyperref}

\hypersetup{pdftitle={An algebraic obstruction to gradient formulas for Hessian minors},pdfauthor={Zhitong Su}}
\newtheorem{theorem}{Theorem}[section]
\newtheorem{proposition}[theorem]{Proposition}
\theoremstyle{remark}
\newtheorem{remark}[theorem]{Remark}
\newcommand{\R}{\mathbb{R}}
\newcommand{\tr}{\operatorname{tr}}
\DeclareMathOperator{\curl}{curl}
\numberwithin{equation}{section}
\title[Gradient formulas for Hessian minors]{An algebraic obstruction to gradient formulas\\ for Hessian minors}

\date{}

\author{Zhitong Su}

\newcommand{\Addresses}{{

  \bigskip
  \footnotesize
  \begin{flushright}Zhitong Su\\ 
  \textsc{MOE-LCSM\\ School of Mathematics and Statistics\\ Hunan Normal University\\ Changsha 410081, P. R. China}\par\nopagebreak
  \textit{E-mail address}:  \texttt{suzht@hunnu.edu.cn}\end{flushright}

}}

\begin{document}
\begin{abstract}
In dimension two, recall the identity used by Lewicka and Pakzad
\[
  \det D^2v=-\tfrac12\curl\curl(\nabla v\otimes\nabla v).
\]
Through the von Kármán system, this identity relates the Monge--Ampère
equation to the isometric immersion problem in codimension one.
Does a linear formula of this kind exist for the $k$-Hessian?
In this paper we give a negative answer for $3\leq k\leq n$.

We construct strictly convex quadratics $v_j$ and scalars $c_j$ with
$\sum_j c_j(\nabla v_j)^{\otimes k}=0$ and $\sum_j c_j\sigma_k(D^2v_j)=1$.
The same holds for every $k\times k$ Hessian minor.
Using Young diagrams, we also give a representation theoretic explanation
of why $k=2$ is exceptional.
\end{abstract}
\maketitle

\section{Introduction}
For a smooth function $v$ on a domain $\Omega\subset\R^2$, the Hessian determinant
satisfies
\begin{equation}\label{eq:planar}
  \det D^2v=-\tfrac12\curl\curl(\nabla v\otimes\nabla v),
\end{equation}
where $\curl\curl T=\partial_{11}T_{22}+\partial_{22}T_{11}
-2\partial_{12}T_{12}$ for a symmetric matrix field $T$.
In their seminal work, Lewicka and Pakzad~\cite{LP} used
\eqref{eq:planar} and convex integration to construct very weak
solutions of the Monge--Ampère equation
\[
  \det D^2v=f\qquad\text{in }\Omega.
\]
Cao, Hirsch and Inauen~\cite[Theorem~1.1]{CHI} later showed that,
under their assumptions on $\Omega$ and $f$, the
$C^{1,\alpha}(\overline\Omega)$ very weak solutions are dense in
$C^0(\overline\Omega)$ for every $0<\alpha<1/3$.

Lewicka's Monge--Ampère system~\cite[\S1.3]{Lewicka} extends
\eqref{eq:planar} to higher dimensions. For scalar $v$, her generalized
$\curl\curl$ operator applied to $-\tfrac12\nabla v\otimes\nabla v$
gives all the $2\times2$ minors of $D^2v$. Summing over the principal
minors gives the very weak formulation of the $2$-Hessian equation
$\sigma_2(D^2v)=f$ used by Li and Qiu~\cite{LiQiu} to construct infinitely
many very weak solutions to the Dirichlet problem. In coordinates, with
$v_i=\partial_i v$, the sum reads
\begin{equation}\label{eq:second}
   \sigma_2(D^2v)=\tfrac12\sum_{i,j=1}^n
   \big[\partial_{ij}(v_i v_j)-\partial_{ii}(v_j^2)\big].
\end{equation}
We use the convention that $\sigma_k(H)$ is the sum of the principal
$k\times k$ minors of a symmetric matrix $H$, so that $\sigma_n(H)=\det H$.

The isometric immersion equation of Nash and Kuiper~\cite{Nash,Kuiper}
for a metric $g$ on $\Omega\subset\R^n$ is
\begin{equation}\label{eq:nk}
   (Du)^tDu=g,\qquad u\colon\Omega\longrightarrow\R^{n+1}.
\end{equation}
Substituting $u_t(x)=(x+t^2w(x),tv(x))$ and $g_t=I+2t^2A$ into
\eqref{eq:nk} and comparing the coefficients of $t^2$ gives the
von Kármán system (see \cite{LP,SZ})
\begin{equation}\tag{$\ddagger$}\label{eq:vk}
   \tfrac12\nabla v\otimes\nabla v+\operatorname{sym}Dw=A,
   \qquad \operatorname{sym}Dw=\tfrac12(Dw+Dw^t).
\end{equation}
In their seminal work, Lewicka and Pakzad~\cite[(1-4) and Theorem~1.2]{LP}
studied \eqref{eq:vk} by convex integration in connection with the
two-dimensional Monge--Ampère equation (see also Lewicka, Ochoa and
Pakzad~\cite{LOP}).
As $\curl\curl(\operatorname{sym}Dw)=0$ in the plane,
\eqref{eq:vk} gives $\det D^2v=-\curl\curl A$ by \eqref{eq:planar}.
In higher dimensions, applying the generalized $\curl\curl$ operator to
\eqref{eq:vk} and summing over the principal minors gives the $2$-Hessian
equation.
Recently, Inauen and Lewicka~\cite{IL} established a general connection
between the convex integration schemes for the von Kármán system and
the isometric immersion equation in arbitrary dimension and codimension.

For further work on very weak solutions in two dimensions defined through
\eqref{eq:planar}, see \cite{CHI,CSMA,CL}. The isometric immersion
equation \eqref{eq:nk} is studied in \cite{DIS,CHINK,InauenNK} in
codimension one, with related results on global embeddings, isometric
extensions and higher codimension in \cite{CSGlobal,CI,CSWhitney,LPoz,LLi}.
For the von Kármán system \eqref{eq:vk} and its higher codimension
versions, see \cite{LImproved,LRegular,ILthree,ILtwo} in dimension two
and \cite{Lewicka,CHIL} in arbitrary dimension.

The formulation \eqref{eq:planar} used by Lewicka and Pakzad~\cite{LP} and the work
of Li and Qiu~\cite{LiQiu} on the $2$-Hessian equation suggest the
following question for the $k$-Hessian equation.
For $3\leq k\leq n$, does there exist a linear differential
operator $P$ on symmetric $k$-tensor fields such that
\begin{equation}\label{eq:question}
       P\big((\nabla v)^{\otimes k}\big)=\sigma_k(D^2v)
       \qquad\text{for every smooth }v?
\end{equation}

\begin{theorem}\label{thm:main}
Let $3\leq k\leq n$. There are positive definite symmetric $n\times n$ matrices
$H_1,\ldots,H_m$ and real numbers $c_1,\ldots,c_m$ such that
\begin{equation}\label{eq:relation}
   \sum_{j=1}^m c_j(H_j x)^{\otimes k}=0\quad(\forall\,x\in\R^n),
   \qquad
   \sum_{j=1}^m c_j\,\sigma_k(H_j)=1.
\end{equation}
The matrices $H_j$ can be chosen in any prescribed neighborhood of the identity.
Consequently, on any nonempty open subset of $\R^n$, no linear map from
smooth symmetric $k$-tensor fields to distributions satisfies \eqref{eq:question}, even if the
identity is required only for strictly convex homogeneous quadratics.
\end{theorem}

If \eqref{eq:question} held for every smooth $v$, it would require
$\sigma_k(D^2v)$ to be a $k$-fold divergence (see Remark~\ref{rem:divergence}).
It follows from Olver's classification of higher-order
divergences~\cite[Theorem~3.7]{Olver} that, for $k>2$,
a smooth function $F(D^2v)$ of the Hessian $D^2 v$ alone cannot be a $k$-fold
divergence for every smooth $v$ unless $F$ is constant.

There is a reason to test \eqref{eq:question} on quadratics. For example,
every quadratic $v$ satisfies
\[
  (\partial_{11}v)^k=\frac1{k!}\,\partial_1^k\big((\partial_1v)^k\big),
\]
simply because $\partial_1v$ is affine. Olver's theorem rules out this
representation on all smooth functions for $k>2$. In the case of
$\sigma_k$, Theorem~\ref{thm:main} gives a finite family of quadratics
on which every proposed linear map fails.

If $v\in W^{1,2}_{\mathrm{loc}}$ on a domain in $\R^2$, the entries of
$\nabla v\otimes\nabla v$ are locally integrable. Hence the right hand
side of \eqref{eq:planar} still defines a distribution, the very weak
Hessian determinant studied by Iwaniec~\cite{Iwaniec}.
For $k>2$, the sharpness results of Baer and
Jerison~\cite[Theorem~1.3]{BJ} (the determinant) and Tu, Chen and
Qiu~\cite[Theorem~1.2 and \S4, Case~1]{TCQ} (the $k$-Hessian) give
another proof that \eqref{eq:question} fails for smooth functions.
Their examples yield $v_j\to0$ in $W^{1,k}$ and a fixed
test function $\varphi$ such that $\int\varphi\,\sigma_k(D^2v_j)$ is
unbounded (see Remark~\ref{rem:sharpness}). If \eqref{eq:question} held with smooth coefficients,
integration by parts as in Olver~\cite[proof of Theorem~4.1]{Olver}
would give
\[
  \int\varphi\,\sigma_k(D^2v_j)
   =\int\big\langle P^*\varphi,(\nabla v_j)^{\otimes k}\big\rangle
   \longrightarrow 0 ,
\]
since $P^*\varphi$ is bounded and $\nabla v_j\to0$ in $L^k$.

Our argument on quadratics starts from the polynomial
$H\mapsto(b^tHx)^k$. Since $H$ is symmetric,
$b^tHx=\tr\bigl(H(x\odot b)\bigr)$, where $x\odot b=(xb^t+bx^t)/2$
is the symmetrized outer product of $x$ and $b$. Its image lies in
$\operatorname{span}\{x,b\}$, so any three or more of its columns are
linearly dependent. Thus all its minors of order at least three vanish.

\subsection*{Acknowledgements} 
The author would like to thank Wentao Cao, Changzheng Li, Jieheng Zeng for helpful discussions.

\subsection*{AI disclosure} 
The initial argument came to the author in May 2026. A large language model (LLM) later suggested the argument on representation theory in Section 3. Both arguments appear in this paper. The author subsequently used the LLM to help draft the manuscript and check it for errors. The author takes full responsibility for the paper.

\section{Proof in arbitrary dimension}

For $v_H(x)=\tfrac12 x^tHx$ with $H$ symmetric, \eqref{eq:question}
would require $P$ to send the field $x\mapsto(Hx)^{\otimes k}$ to the
constant $\sigma_k(H)$. By linearity, every linear relation among these
fields would then hold among the corresponding constants. We shall
construct a relation for which this fails.

To find such a relation, evaluate $(Hx)^{\otimes k}$ on $k$ copies of
a vector $b$. With the inner product
$\langle H,K\rangle=\tr(HK)$ on $\mathbb{R}^{n\times n}_{\mathrm{sym}}$, we have
\begin{equation}\label{eq:rank}
  (Hx)^{\otimes k}[b,\ldots,b]=(b^tHx)^k
       =\langle H,x\odot b\rangle^k,\qquad
  x\odot b=\tfrac12(xb^t+bx^t).
\end{equation}
The columns of the symmetrized outer product $x\odot b$ lie in
$\operatorname{span}\{x,b\}$. Hence $\sigma_k(x\odot b)=0$ for $k\geq3$.

The idea is to expand $\sigma_k(K)$ itself in powers of linear forms.
Indeed, substituting $K=x\odot b$ in such an expansion gives
\[
  \sigma_k(K)=\sum_j d_j\langle H_j,K\rangle^k
  \qquad\Longrightarrow\qquad
  \sum_j d_j(b^tH_jx)^k=\sigma_k(x\odot b)=0.
\]
Since a symmetric tensor is determined by its values on $k$ copies of
$b$ as $b$ varies, this gives the relation among the fields. It remains
to see why the same weights give $\sum_j d_j\sigma_k(H_j)\ne0$.
In fact, matching coefficients in the expansion expresses this last
sum as a positive sum of squares. We prove this for a general
nonzero homogeneous polynomial vanishing on all symmetrized outer products.

\begin{proposition}\label{prop:separation}
Let $p$ be a nonzero real homogeneous polynomial of degree $k$ on
$\mathbb{R}^{n\times n}_{\mathrm{sym}}$ such that $p(a\odot b)=0$ for all
$a,b\in\R^n$. For every nonempty open set
$U\subset\mathbb{R}^{n\times n}_{\mathrm{sym}}$, there exist
$H_1,\ldots,H_m\in U$ and real numbers $c_1,\ldots,c_m$ satisfying
\[
  \sum_{j=1}^m c_j(H_jx)^{\otimes k}=0\quad(\forall\,x\in\R^n),
  \qquad \sum_{j=1}^m c_j\,p(H_j)=1.
\]
\end{proposition}

\begin{proof}
We seek an expansion of $p(K)$ in the powers $\langle H_j,K\rangle^k$.
Here $K$ is the variable, and we are free to choose the $H_j$ in $U$.
Choose an orthonormal basis of $\mathbb{R}^{n\times n}_{\mathrm{sym}}$
and write $h=(h_1,\ldots,h_N)$ and $z=(z_1,\ldots,z_N)$ for the
coordinates of $H$ and $K$, respectively, where $N=n(n+1)/2$. Then
\begin{equation}\label{eq:multinomial}
  \langle H,K\rangle^k=(h_1z_1+\cdots+h_Nz_N)^k
     =\sum_{|\alpha|=k}\binom{k}{\alpha}h^\alpha z^\alpha,
  \qquad \binom{k}{\alpha}=\frac{k!}{\alpha_1!\cdots\alpha_N!}.
\end{equation}
Here $h^\alpha=h_1^{\alpha_1}\cdots h_N^{\alpha_N}$, and similarly for $z^\alpha$.

Write $p(K)=\sum_{|\alpha|=k}p_\alpha z^\alpha$ and let $m$ be the
number of monomials of degree $k$ in $N$ variables. These monomials
form a basis of the space of homogeneous polynomials of degree $k$ in
$z$. We claim that the powers $\langle H,K\rangle^k$, with $H\in U$,
span this $m$-dimensional space.

In the basis $\{\binom{k}{\alpha}z^\alpha:|\alpha|=k\}$,
\eqref{eq:multinomial} identifies $\langle H,K\rangle^k$ with the column
$(h^\alpha)_{|\alpha|=k}\in\R^m$. If $(a_\alpha)_{|\alpha|=k}$ is
orthogonal to all these columns as $H$ ranges over $U$, then
\[
  \sum_{|\alpha|=k}a_\alpha h^\alpha=0
  \qquad(\forall\,H\in U,\ \text{with }h\text{ the coordinate vector of }H).
\]
\looseness=-1
Since $U$ is nonempty and open, this polynomial in $h_1,\ldots,h_N$ is identically zero,
so every $a_\alpha$ is zero. The columns therefore span $\R^m$,
which proves the claim. We may thus choose $H_1,\ldots,H_m\in U$
so that the powers $\langle H_j,K\rangle^k$ form a basis. In particular,
there exist $d_1,\ldots,d_m\in\R$ such that
\begin{equation}\label{eq:power-expansion}
  p(K)=\sum_{j=1}^m d_j\langle H_j,K\rangle^k
  \qquad\bigl(\forall\,K\in\mathbb{R}^{n\times n}_{\mathrm{sym}}\bigr).
\end{equation}

To obtain the identity $\sum_{j=1}^m c_j(H_jx)^{\otimes k}=0$
$(\forall\,x\in\R^n)$, we first take $K=x\odot b$ in \eqref{eq:power-expansion}.
By the hypothesis on $p$ and \eqref{eq:rank},
\[
  0=p(x\odot b)
   =\sum_{j=1}^m d_j\langle H_j,x\odot b\rangle^k
   =\sum_{j=1}^m d_j(b^tH_jx)^k
   \qquad(\forall\,x,b\in\R^n).
\]
Fix $x$ and regard the last sum as a polynomial in $b$. The coefficient
of $b_{i_1}\cdots b_{i_k}$ is the $(i_1,\ldots,i_k)$-entry of the
symmetric tensor $\sum_j d_j(H_jx)^{\otimes k}$ multiplied by the number
of distinct permutations of $(i_1,\ldots,i_k)$. Since every coefficient
vanishes, the tensor $\sum_j d_j(H_jx)^{\otimes k}$ is zero for every
$x\in\R^n$.

\looseness=-1
To obtain $\sum_{j=1}^m c_jp(H_j)=1$, write $h^{(j)}$ for the coordinates of $H_j$.
Expanding $p(H_j)$, we obtain
\[
  \sum_{j=1}^m d_jp(H_j)
  =\sum_{|\alpha|=k}p_\alpha\sum_{j=1}^m d_j\bigl(h^{(j)}\bigr)^\alpha
  =\sum_{|\alpha|=k}\frac{p_\alpha^2}{\binom{k}{\alpha}}>0.
\]
The second equality follows by comparing the coefficients of $z^\alpha$
in \eqref{eq:power-expansion} using \eqref{eq:multinomial}, and the
inequality holds since $p$ is nonzero. Thus we may set
$c_j=d_j/\sum_i d_i p(H_i)$. This preserves the tensor identity and
gives $\sum_j c_jp(H_j)=1$.
\end{proof}

\begin{proof}[Proof of Theorem~\ref{thm:main}]
Since $a\odot b$ has rank at most two, every minor of order $k\geq3$
vanishes on $a\odot b$. In particular, $\sigma_k(a\odot b)=0$, whereas
$\sigma_k(I)=\binom nk>0$. Given any neighborhood of $I$, choose an
open ball $U$ about $I$ contained in that neighborhood and small enough
that all its matrices are positive definite. Applying
Proposition~\ref{prop:separation} with $p=\sigma_k$ and this choice
of $U$ gives \eqref{eq:relation}. The same argument applies to any linear combination
of minors of order $k$ that is nonzero on symmetric matrices.
For any $k$-element row and column sets $R,C$, interchange the elements
of $R\setminus C$ and $C\setminus R$ in pairs, fixing all other indices.
The resulting permutation matrix $H$ is symmetric and $\det H_{R,C}=\pm1$.

To see why \eqref{eq:question} cannot hold, take the strictly convex
quadratic functions $v_j(x)=\tfrac12 x^tH_jx$ on a nonempty open set
$\Omega\subset\R^n$. For each $j$,
\[
  \nabla v_j(x)=H_jx,\qquad D^2v_j(x)=H_j\qquad(x\in\Omega).
\]
If a linear map $P$ satisfied \eqref{eq:question} on these quadratics,
we would have
\[
  P\bigl((H_jx)^{\otimes k}\bigr)=\sigma_k(H_j)
  \quad\text{in }\mathcal D'(\Omega)\qquad(1\leq j\leq m).
\]
Multiplying by $c_j$ and summing, we would obtain from \eqref{eq:relation}
\[
  0=P(0)
   =P\!\left(\sum_{j=1}^m c_j(H_jx)^{\otimes k}\right)
   =\sum_{j=1}^m c_j P\bigl((H_jx)^{\otimes k}\bigr)
   =\sum_{j=1}^m c_j\sigma_k(H_j)=1.
\]
This is impossible, since the constant distribution $1$ is nonzero on
every nonempty open set.
\end{proof}

\begin{remark}\label{rem:divergence}
We explain why a differential operator satisfying \eqref{eq:question}
for every smooth $v$ would give a $k$-fold divergence formula.
Write $T_v=(\nabla v)^{\otimes k}$ and
\[
  P(T)=\sum_{|\alpha|\leq m}a_\alpha(x)[\partial^\alpha T],
\]
where $m$ is the order of $P$ and each $a_\alpha(x)$ is a linear
functional on symmetric $k$-tensors. Fix $x_0$ and set
$v(x)=u(t(x-x_0))$ for $u\in C^\infty(\R^n)$. Each of the $k$ gradient
factors contributes a power of $t$, and each further derivative contributes
one more. At $x_0$, \eqref{eq:question} becomes
\[
  \sum_\alpha t^{k+|\alpha|}
     a_\alpha(x_0)[\partial^\alpha T_u(0)]
     =t^{2k}\sigma_k(D^2u(0)).
\]
Comparing the coefficients of $t^{2k}$ leaves only the terms with
$|\alpha|=k$. Applying the resulting identity to $u(\,\cdot\,+y)$
and keeping $x_0$ fixed, we obtain
\[
  \sigma_k(D^2u(y))=\sum_{|\alpha|=k}
    \partial_y^\alpha\!\left(a_\alpha(x_0)[T_u(y)]\right)
    \qquad(\forall\,y\in\R^n).
\]
The coefficients $a_\alpha(x_0)$ are constant in $y$, so all $k$
derivatives act on the tensor field in each summand.
By Olver's classification~\cite[Theorem~3.7]{Olver}, an $r$-fold divergence depending
only on derivatives of order $s$ is an affine combination of $r$-th order
hyperjacobians whose arguments are derivatives of order $s-r$. Here
$s=2$ and $r=k>2$, so only the constant term can occur.
\end{remark}

\begin{remark}\label{rem:sharpness}
For $k=n$, take $p=n$ and $1<s<2-2/n$ in Baer and
Jerison~\cite[Theorem~1.3]{BJ}. Their $B(s,n)$ norm controls the
$W^{1,n}$ norm. For $3\leq k\leq n$, we follow Tu, Chen and
Qiu~\cite[\S4, Case~1]{TCQ}. By their Lemma~4.1, there is a
$g\in C_c^\infty(B_1)$ such that
$C:=\int_{\R^n}|x|^2\sigma_k(D^2g)\,dx\ne0$. Translating coordinates,
we may assume $0\in\Omega$. Choose $\varphi\in C_c^\infty(\Omega)$
equal to $|x|^2$ near $0$ and set
\[
  v_\varepsilon(x)=\varepsilon^\rho g(x/\varepsilon),
  \qquad 1-\frac nk<\rho<2-\frac{n+2}{k}.
\]
Such a $\rho$ exists since $k>2$. For small $\varepsilon$, a change
of variables gives
\[
  \|v_\varepsilon\|_{W^{1,k}(\Omega)}
     =O(\varepsilon^{\rho-1+n/k})\longrightarrow0,\qquad
  \int_\Omega\varphi\,\sigma_k(D^2v_\varepsilon)\,dx
     =C\varepsilon^{k\rho-2k+n+2},
\]
and the last exponent is negative.
\end{remark}

\section{Young diagrams for the determinant}\label{sec:young}

For the determinant one can also see the obstruction in the shape of a
Young diagram. Take $V=\mathbb C^k$ and regard $H$ as a symmetric
bilinear form on $V$. Since $H\in\operatorname{Sym}^2 V^*$, the space
of homogeneous polynomials of degree $k$ in $H$ is naturally identified
with $\operatorname{Sym}^k(\operatorname{Sym}^2 V)$.
The linear span of the polynomials $H(a,b)^k$
is the image of the map
\[
\begin{aligned}
  \mu:\operatorname{Sym}^k V\otimes\operatorname{Sym}^k V
  &\longrightarrow \operatorname{Sym}^k(\operatorname{Sym}^2 V),\\
  a^{\otimes k}\otimes b^{\otimes k}
  &\longmapsto [H\longmapsto H(a,b)^k].
\end{aligned}
\]
Polarization in $a$ and $b$ defines $\mu$ on the whole tensor product.

Suppose $P(T_H)=\det H$ for all positive definite $H$, where
$T_H(x)=(Hx)^{\otimes k}$. The fields $T_H$ span a finite dimensional
space $E$ since their entries are polynomials of degree $k$ in $x$.
Choose a maximal linearly independent family of evaluations
$T\mapsto T(x_j)[b_j,\ldots,b_j]$ on $E$, $1\leq j\leq N$.
If they all vanish on $T$, maximality gives $T(x)[b,\ldots,b]=0$
for every $x,b$. Comparing coefficients in $b$ gives $T=0$.
Thus the $N$ independent evaluations have trivial common kernel, so
$N=\dim E$ and they form a basis of $E^*$.

For a test function $\varphi$ of integral one, the functional
$T\mapsto\langle P(T),\varphi\rangle$ belongs to $E^*$. Thus for
some scalars $c_j$,
\[
  \det H=\langle P(T_H),\varphi\rangle
        =\sum_{j=1}^N c_j(b_j^tHx_j)^k.
\]
This polynomial identity extends from the positive definite cone to all
real symmetric matrices and then to complex ones. Hence
$\det\in\operatorname{im}\mu$.

For $A\in\operatorname{GL}(V)$, the action on polynomials in $H$ is
$(A\cdot f)(H)=f(A^tHA)$. The map $\mu$ is equivariant since
\[
  \bigl(A\cdot\mu(a^{\otimes k}\otimes b^{\otimes k})\bigr)(H)
   =H(Aa,Ab)^k
   =\mu\bigl((Aa)^{\otimes k}\otimes(Ab)^{\otimes k}\bigr)(H).
\]
The identity
$\det(A^tHA)=(\det A)^2\det H$ identifies the determinant line with
$(\bigwedge^k V)^{\otimes2}$. Its Young diagram is the rectangle
$(2^k)=(2,\ldots,2)$ with $k$ rows of length two.

To see which diagrams can occur in the source, apply the Pieri
rule~\cite[\S6.1, (6.8)]{FH}. Starting with a row of $k$ boxes, we add
$k$ more, with at most one new box in each column. A third row would
require two new boxes in the first column. Hence the only possible
partitions are
\begin{equation}\label{eq:pieri}
   \operatorname{Sym}^k V\otimes\operatorname{Sym}^k V
    \cong\bigoplus_{j=0}^{k}\mathbb S_{(2k-j,j)}V ,
\end{equation}
where $\mathbb S_\lambda V$ is the irreducible representation indexed
by $\lambda$. By complete reducibility, every irreducible representation in
the image occurs in the source. For $k\geq3$ the determinant diagram has
too many rows. For $k=2$, taking $j=2$ in \eqref{eq:pieri} gives exactly
$(2,2)$, and the differential formula is \eqref{eq:planar}.

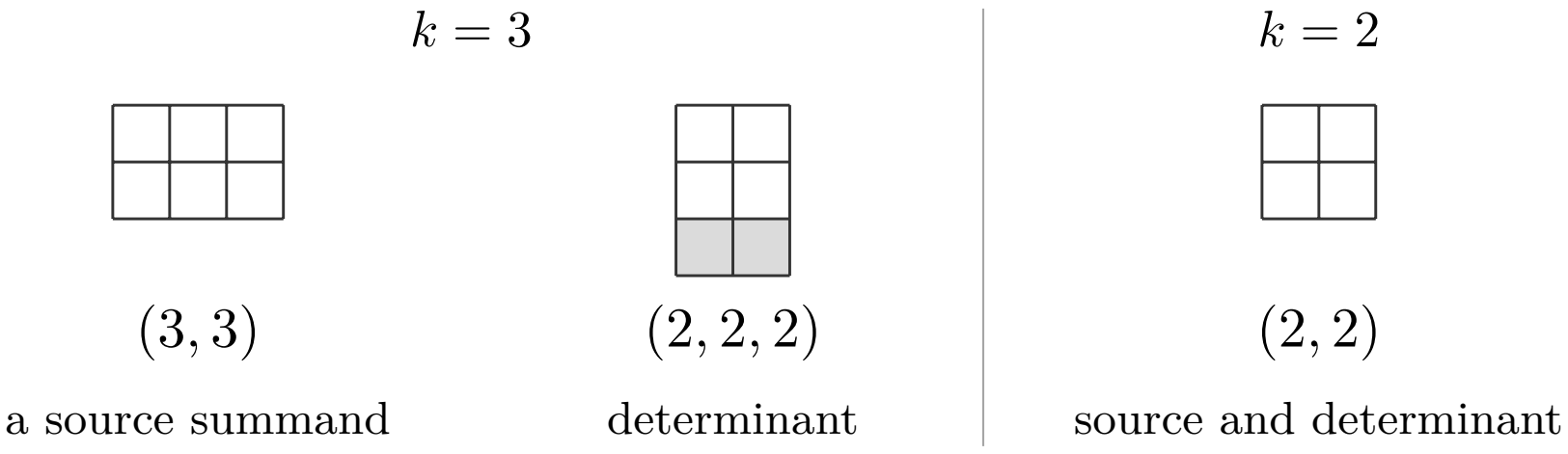
\begin{figure}[htbp]
\centering
\begin{tikzpicture}[x=3.9mm,y=3.9mm,
    box/.style={draw=black!80,line width=.55pt},
    heading/.style={font=\small}, annotation/.style={font=\footnotesize}]
  \node[heading] at (7.1,2.35) {$k=3$};
  \node[heading] at (22,2.35) {$k=2$};
  \draw[black!35,line width=.4pt] (16.1,2.7) -- (16.1,-5.0);
  \begin{scope}[shift={(0.8,0)}]
    \draw[box] (0,1) grid[step=3.9mm] (3,-1);
    \node at (1.5,-3.0) {$(3,3)$};
    \node[annotation] at (1.5,-4.5) {a source summand};
  \end{scope}
  \begin{scope}[shift={(10.7,0)}]
    \fill[black!14] (0,-2) rectangle (2,-1);
    \draw[box] (0,1) grid[step=3.9mm] (2,-2);
    \node at (1,-3.0) {$(2,2,2)$};
    \node[annotation] at (1,-4.5) {determinant};
  \end{scope}
  \begin{scope}[shift={(21,0)}]
    \draw[box] (0,1) grid[step=3.9mm] (2,-1);
    \node at (1,-3.0) {$(2,2)$};
    \node[annotation] at (1,-4.5) {source and determinant};
  \end{scope}
\end{tikzpicture}
\caption{At $k=3$ every source diagram has at most two rows, while the
determinant needs the shaded third row. At $k=2$ the determinant diagram
itself occurs in the source.}\label{fig:young}
\end{figure}

For $n>k$, the same argument would give
$\sigma_k(H)=\sum_j c_j(b_j^tHx_j)^k$ for every symmetric $n\times n$
matrix $H$. Taking $H=\operatorname{diag}(K,0)$ with $K$ symmetric of
size $k$ gives
\[
  \det K=\sum_j c_j(\widetilde b_j^tK\widetilde x_j)^k,
\]
where the tildes denote projection onto the first $k$ coordinates.
This is the identity just ruled out in dimension $k$.

\section{An explicit computation of the determinant in dimension three}

Here one can check the obstruction using just the six independent
entries of the Hessian. For $v_H(x)=\tfrac12 x^tHx$ write
\[
  H=\begin{pmatrix}a&b&c\\ b&d&e\\ c&e&f\end{pmatrix},
  \qquad \det H=adf+2bce-ae^2-dc^2-fb^2 .
\]
In this determinant replace each diagonal entry by its partial derivative
and each off-diagonal entry by half its partial derivative. The resulting operator is
\[
  \mathcal D=\partial_a\partial_d\partial_f
      +\tfrac14\partial_b\partial_c\partial_e
      -\tfrac14\big(\partial_a\partial_e^2+
                 \partial_d\partial_c^2+\partial_f\partial_b^2\big).
\]
On the five monomials of the determinant this gives
\[
  \mathcal D(\det H)=1+\tfrac12+\tfrac12+\tfrac12+\tfrac12=3.
\]

What does $\mathcal D$ do to a component of the gradient tensor?
Contract the tensor with $y^{\otimes3}$ and put $\ell=y^tHx$. Write
$\ell_a,\ldots,\ell_f$ for the coefficients of the six entries in
this linear form. Three derivatives of $\ell^3$ give six times the
product of the corresponding coefficients, so
\[
  \mathcal D(\ell^3)=6\det
  \begin{pmatrix}
     \ell_a & \ell_b/2 & \ell_c/2\\
     \ell_b/2 & \ell_d & \ell_e/2\\
     \ell_c/2 & \ell_e/2 & \ell_f
  \end{pmatrix}
  =6\det\!\left(\frac{xy^t+yx^t}{2}\right)=0 .
\]
Indeed, the columns of the symmetrized outer product $x\odot y$ lie in
the span of $x$ and $y$.
Comparing the coefficients of $y$ in $\mathcal D((y^tHx)^3)=0$ now
gives $\mathcal D((Hx)^{\otimes3})=0$ for each $x$.

If a linear map $P$ recovered $\det H$ for all positive definite $H$,
the identity $P((Hx)^{\otimes3})=\det H$ would hold in a neighborhood
of $I$. Writing $h=(a,b,c,d,e,f)$, we have
\[
  (Hx)^{\otimes3}=\sum_{|\alpha|=3}h^\alpha T_\alpha(x),
  \qquad
  P\bigl((Hx)^{\otimes3}\bigr)=\sum_{|\alpha|=3}h^\alpha P(T_\alpha)
\]
by linearity. Since $\mathcal D$ acts only on the monomials $h^\alpha$,
\[
  3=\mathcal D(\det H)
   =\mathcal D P\bigl((Hx)^{\otimes3}\bigr)
   =P\bigl(\mathcal D((Hx)^{\otimes3})\bigr)=P(0)=0,
\]
a contradiction.

\Addresses

\begin{thebibliography}{10}

\bibitem{BJ} E. Baer and D. Jerison,
\href{https://doi.org/10.1016/j.jfa.2015.05.001}{Optimal function spaces for continuity of the Hessian determinant as a distribution},
\emph{J. Funct. Anal.} \textbf{269} (2015), 1482--1514.

\bibitem{CHI} W. Cao, J. Hirsch and D. Inauen,
\href{https://doi.org/10.1007/s00526-025-03019-0}{$C^{1,1/3-}$ very weak solutions to the two dimensional Monge--Ampère equation},
\emph{Calc. Var. Partial Differential Equations} \textbf{64} (2025), Paper No.~160.


\bibitem{FH} W. Fulton and J. Harris,
\href{https://doi.org/10.1007/978-1-4612-0979-9}{\emph{Representation Theory: A First Course}},
Graduate Texts in Mathematics, vol.~129, Springer-Verlag, New York, 1991.

\bibitem{IL} D. Inauen and M. Lewicka,
\href{https://arxiv.org/abs/2611.24712}{Flexibility for the Monge--Ampère system implies flexibility for isometric immersions into Riemannian manifolds},
arXiv:2611.24712 (2026).

\bibitem{Iwaniec} T. Iwaniec,
On the concept of the weak Jacobian and Hessian,
in \emph{Papers on Analysis}, Rep. Univ. Jyväskylä Dep. Math. Stat.,
vol.~83, 2001, 181--205.

\bibitem{Lewicka} M. Lewicka,
\href{https://doi.org/10.1137/24M1634126}{The Monge--Ampère system: convex integration in arbitrary dimension and codimension},
\emph{SIAM J. Math. Anal.} \textbf{57} (2025), 601--636.

\bibitem{LP} M. Lewicka and M.~R. Pakzad,
\href{https://doi.org/10.2140/apde.2017.10.695}{Convex integration for the Monge--Ampère equation in two dimensions},
\emph{Anal. PDE} \textbf{10} (2017), 695--727.

\bibitem{LiQiu} T. Li and G. Qiu,
\href{https://doi.org/10.1016/j.jde.2025.113577}{Very weak solutions of the Dirichlet problem for $2$-Hessian equation},
\emph{J. Differential Equations} \textbf{444} (2025), Paper No.~113577.

\bibitem{Olver} P.~J. Olver,
\href{https://doi.org/10.1017/S0308210500013020}{Hyperjacobians, determinantal ideals and weak solutions to variational problems},
\emph{Proc. Roy. Soc. Edinburgh Sect. A} \textbf{95} (1983), 317--340.

\bibitem{SZ} Z. Su and W. Zhang,
\href{https://arxiv.org/abs/2504.21300}{A decomposition lemma in convex integration via classical algebraic geometry},
arXiv:2504.21300 (2025), revised 2026.

\bibitem{TCQ} Q. Tu, W. Chen and X. Qiu,
\href{https://doi.org/10.1017/S0004972719001138}{The distributional $k$-Hessian in fractional Sobolev spaces},
\emph{Bull. Aust. Math. Soc.} \textbf{101} (2020), 496--507.

\bibitem{Nash} J. Nash,
\href{https://doi.org/10.2307/1969840}{$C^1$ isometric imbeddings},
\emph{Ann. of Math.} (2) \textbf{60} (1954), 383--396.

\bibitem{Kuiper} N.~H. Kuiper,
On $C^1$-isometric imbeddings.
\href{https://doi.org/10.1016/S1385-7258(55)50075-8}{I},
\href{https://doi.org/10.1016/S1385-7258(55)50093-X}{II},
\emph{Indag. Math.} \textbf{17} (1955), 545--556 and 683--689.

\bibitem{CSMA} W. Cao and L. Székelyhidi, Jr.,
\href{https://doi.org/10.1007/s11425-018-9516-7}{Very weak solutions to the two-dimensional Monge--Ampère equation},
\emph{Sci. China Math.} \textbf{62} (2019), 1041--1056.

\bibitem{CL} L. Codenotti and M. Lewicka,
\href{https://doi.org/10.3934/eect.2019015}{Visualization of the convex integration solutions to the Monge--Ampère equation},
\emph{Evol. Equ. Control Theory} \textbf{8} (2019), 273--300.

\bibitem{DIS} C. De Lellis, D. Inauen and L. Székelyhidi, Jr.,
\href{https://doi.org/10.4171/RMI/1019}{A Nash--Kuiper theorem for $C^{1,1/5-\delta}$ immersions of surfaces in $3$ dimensions},
\emph{Rev. Mat. Iberoam.} \textbf{34} (2018), 1119--1152.

\bibitem{CHINK} W. Cao, J. Hirsch and D. Inauen,
\href{https://arxiv.org/abs/2503.13867}{A Nash--Kuiper theorem for isometric immersions beyond Borisov's exponent},
arXiv:2503.13867 (2025).

\bibitem{InauenNK} D. Inauen,
\href{https://arxiv.org/abs/2603.08382}{Flexibility of codimension one $C^{1,\theta}$ isometric immersions},
arXiv:2603.08382 (2026).

\bibitem{CSGlobal} W. Cao and L. Székelyhidi, Jr.,
\href{https://doi.org/10.4310/jdg/1668186787}{Global Nash--Kuiper theorem for compact manifolds},
\emph{J. Differential Geom.} \textbf{122} (2022), 35--68.

\bibitem{CI} W. Cao and D. Inauen,
\href{https://doi.org/10.4171/CMH/564}{Rigidity and flexibility of isometric extensions},
\emph{Comment. Math. Helv.} \textbf{99} (2024), 39--80.

\bibitem{CSWhitney} W. Cao and L. Székelyhidi, Jr.,
\href{https://doi.org/10.1016/j.aim.2024.110040}{On the isometric version of Whitney's strong embedding theorem},
\emph{Adv. Math.} \textbf{460} (2025), Paper No.~110040.

\bibitem{LPoz} M. Lewicka,
\href{https://arxiv.org/abs/2511.16305}{Full flexibility of isometric immersions of metrics with low Hölder regularity in Poznyak theorem's dimension},
arXiv:2511.16305 (2025).

\bibitem{LLi} M. Lewicka and H. Li,
\href{https://arxiv.org/abs/2607.15838}{Flexibility of the isometric immersion system in arbitrary dimension and codimension and the energy scaling of prestrained thin films},
arXiv:2607.15838 (2026).

\bibitem{LImproved} M. Lewicka,
\href{https://doi.org/10.57262/die038-0304-141}{The Monge--Ampère system: convex integration with improved regularity in dimension two and arbitrary codimension},
\emph{Differential Integral Equations} \textbf{38} (2025), 141--174.

\bibitem{LRegular} M. Lewicka,
\href{https://doi.org/10.1016/j.jfa.2025.111064}{The Monge--Ampère system in dimension two: a regularity improvement},
\emph{J. Funct. Anal.} \textbf{289} (2025), Paper No.~111064.

\bibitem{ILthree} D. Inauen and M. Lewicka,
\href{https://doi.org/10.4171/RMI/1643}{The Monge--Ampère system in dimension two and codimension three},
\emph{Rev. Mat. Iberoam.} \textbf{42} (2026), 2099--2136.

\bibitem{ILtwo} D. Inauen and M. Lewicka,
\href{https://arxiv.org/abs/2504.03582}{The Monge--Ampère system in dimension two is fully flexible in codimension two},
arXiv:2504.03582 (2025).

\bibitem{CHIL} W. Cao, J. Hirsch, D. Inauen and M. Lewicka,
\href{https://doi.org/10.1016/j.jde.2026.114839}{Full flexibility of the Monge--Ampère system in codimension $d_*-d+1$},
\emph{J. Differential Equations} \textbf{488} (2026), Paper No.~114839.

\bibitem{LOP} M. Lewicka, P. Ochoa and M.~R. Pakzad,
\href{https://doi.org/10.57262/die/1435064543}{Variational models for prestrained plates with Monge--Ampère constraint},
\emph{Differential Integral Equations} \textbf{28} (2015), 861--898.
\end{thebibliography}
\end{document}